\documentclass{iopjournal}

\usepackage{amsfonts}
\usepackage{amsmath}
\usepackage{amssymb}
\usepackage{amsthm}
\usepackage{algorithm}
\usepackage{algorithmicx}
\usepackage{algpseudocode}

\usepackage{graphicx}
\usepackage{subcaption}
\newcommand{\fa}{\mathbb{\forall}}

\newcommand{\subspace}{\hookrightarrow}
\newcommand{\R}{\mathbb{R}}

\newcommand{\C}{\mathbb{C}}

\newcommand{\cl}{\overline}

\newcommand{\bm}{\mathbf{m}}
\newcommand{\bd}{\mathbf{d}}
\newcommand{\bff}{\mathbf{f}}
\newcommand{\bx}{\mathbf{x}}
\newcommand{\by}{\mathbf{y}}
\newcommand{\bz}{\mathbf{z}}
\newcommand{\bn}{\mathbf{n}}
\newcommand{\bM}{\mathbf{M}}
\newcommand{\bS}{\mathbf{S}}
\newcommand{\bB}{\mathbf{B}}
\newcommand{\cD}{\mathcal{D}}
\newcommand{\bs}{\mathbf{s}}
\newcommand{\bb}{\mathbf{b}}
\newcommand{\bc}{\mathbf{c}}
\newcommand{\br}{\mathbf{r}}
\newcommand{\bZ}{\mathbf{Z}}
\newcommand{\bLambda}{\mathbf{\Lambda}}
\newcommand{\cZ}{\mathcal{Z}}
\newcommand{\bP}{\mathbf{P}}
\newcommand{\bI}{\mathbf{I}}
\newcommand{\bJ}{\mathbf{J}}

\newcommand{\cS}{\mathcal{S}}
\newcommand{\cM}{\mathcal{M}}
\newcommand{\cB}{\mathcal{B}}
\newcommand{\cR}{\mathcal{R}}

\newtheorem{theorem}{Theorem}

\newtheorem{proposition}{Proposition}

\newtheorem{remark}{Remark}

\begin{document}

%\articletype{Article type} %	 e.g. Paper, Letter, Topical Review...
\articletype{Paper} %	 e.g. Paper, Letter, Topical Review...

\title{Data-driven reduced order models for a Helmholtz inverse boundary value problem}

\author{Andreas Tataris $^{1*}$\orcid{0000-0003-3982-6806} and Alexander V. Mamonov $^2$\orcid{0000-0002-1270-7535}}

\affil{$^1$Inria, ENSTA Paris, UMA, Institut Polytechnique de Paris, France}

\affil{$^2$Department of Mathematics, University of Houston, Houston, TX, USA }

\affil{$^*$Author to whom any correspondence should be addressed.}

\email{andreas.tataris@inria.fr}


\begin{abstract}
In this paper we solve numerically the inverse scattering problem of estimating the acoustic velocity of a Helmholtz partial differential equation with mixed impedance and Neumann boundary conditions using reduced order models (ROMs).  
The ROM is a Galerkin projection of the Helmholtz operator onto a subspace spanned 
by its solution snapshots at certain wavenumbers. The key property of the ROM is that
it can be constructed in a data-driven manner using the measurements acquired on the impedance part of the boundary.
This allows us to build a novel misfit functional that utilizes the data driven ROM. Consequently, the acoustic velocity is reconstructed via 
non-linear optimization that minimizes this ROM misfit functional. Such an approach outperforms the conventional
methods based on data misfit minimization also know as full waveform inversion (FWI). We test the proposed method numerically and compare it to the conventional FWI on two classical seismic imaging benchmarks in two spatial dimensions.
\end{abstract}
\section{Introduction}
Imaging with waves has many scientific and industrial applications where the interior of inaccessible domains needs to be examined without having physical access to it. For example, in seismic, radar, medical imaging and non-destructive testing, boundary traces of scattered waves are used as input in methods for estimating scatterers and materials of physically inaccessible media. 
Such problems are formulated as inverse boundary value or scattering problems for wave equations that describe the underlying governing physics. 
In this paper we consider a frequency domain framework for the wave equation, described by the Helmholtz partial differential equation (PDE).

The standard approach used for solving inverse problems for the Helmholtz equation, or any wave equation for that matter, is the so-called full waveform inversion (FWI) method.
The FWI is based on minimizing a least squares data misfit functional subject to the PDE constraints that enforce the wave equation. Typically, the local minimizer of the FWI functional is the solution of the inverse problem and this minimizer is usually obtained using an iterative method.
The FWI being a standard method for solving the inverse problem works well provided an accurate initial guess for the optimization, and availability of the low frequency data. However, an accurate initial guess and/or access to low frequency data are rarely available. In this case, due to the high nonlinearity and non convexity of the FWI functional, the method suffers from the so-called ``cycle-skipping'' effect, i.e., getting stuck in a local minimum that fits the data reasonably well, but does not correspond to a model reasonably close to the true one. For that reason over the last years, substantial effort has been made to improve FWI and/or to find alternatives to it. In this paper we propose one such alternative based on model order reduction.

Reduced order model (ROM) methods were originally developed to speed up the numerical solution of forward problems for PDEs.
For example, projection based (Galerkin) ROMs seek for approximate PDE solutions in subspaces spanned by certain exact solutions of the PDE.
Often, such an approach provides high-quality approximate solutions that are cheap to compute. 
Recently, ROM techniques have been used in solving inverse problems for PDEs in wave propagation and diffusion \cite{borcea2020internal,borcea2014model,borcea2023geophysics,borcea2023waveform,borcea2024data,druskin2016direct,Druskin2021,Tataris2022,Tataris2025,vanLeeuwen_Tataris2023}.
In this context, solution snapshots corresponding to a time or a spectral parameter are used to obtain a ROM via a standard Galerkin projection on the ROM space. The key property is that the resulting ROM projection system can be reconstructed in an exact manner using boundary measurements. As soon as the ROM is reconstructed, many options become available for solving the inverse problem. 
Usually there are two major paths in using ROMs for solving inverse problems for PDEs. The first one is to use ROMs for performing linearized inversion where the internal solutions are approximated using background model information. After this step, the recovered wavefields are plugged in a Lippmann-Schwinger type equation to recover the unknown scatterers. Such inversion methods typically outperform the classical approaches built on Born approximation, and have been recently used for solving inverse problems corresponding to the 1 and 2D Schrödinger equation \cite{vanLeeuwen_Tataris2023,TatarisMamonovHaddarRemisLanczos} and in diffusion \cite{borcea2014model,Druskin2021}. The second major path is to use the data-driven ROM as input for optimization. 
Using ROMs in an optimization framework for solving inverse boundary value problems have been studied extensively in the time domain wave equation \cite{Borcea2020,borcea2023geophysics,borcea2023waveform,borcea2024data,Borcea2025}, and more recently in 1D Helmholtz and 2D Schrödinger scattering, showing clear benefits over the data misfit based FWI, see \cite{Tataris2022,Tataris2025}. 

In this paper we use the ROM framework to solve an inverse boundary value problem for the 2D Helmholtz equation. This extends previous ROM-based inversion methods to a multidimensional Helmholtz setting with variable acoustic velocity and mixed impedance and Neumann boundary conditions. In particular, we consider a multi-frequency and multi-source regime and construct a data-driven ROM directly from boundary measurements. Using measurements taken only on the impedance part of the boundary, we reconstruct the ROM mass and stiffness matrices, whose entries contain volume inner products of the true solution snapshots of the PDE.  
A main difference from previous frequency-domain ROM formulations is that the unknown refractive index enters the Helmholtz operator through the lower order PDE term, and therefore is encoded in the ROM mass matrix. We exploit this structure to formulate the inverse problem in terms of the recovered ROM and introduce a new misfit functional based on the ROM mass matrix. The refractive index is then reconstructed by minimizing this ROM-based functional. Numerical experiments show that this approach gives improved reconstructions compared with conventional FWI.

The paper is organized as follows. In Section \ref{sec:prelim}, we formulate the Helmholtz forward and inverse boundary value problems and introduce the projection ROM. In Section \ref{sec:mainres}, we derive the data-driven ROM construction and present the ROM-based waveform inversion method. In Section \ref{sec:num}, we evaluate the method numerically and compare it with conventional FWI on two-dimensional seismic imaging benchmarks. We conclude the paper with a discussion section. 
\section{Preliminaries and problem formulation}
\label{sec:prelim}
\subsection{Forward boundary value problem}
\label{sec:forward}

We consider the Helmholtz equation with mixed boundary conditions in a smooth, open and bounded domain, $\Omega \subset \R^d, \ d=2,3.$ We denote by
$\mu:=(c_0/c)^2 \in L^\infty(\Omega;\R)$  the refractive index of the Helmholtz operator where $c$ is a variable acoustic velocity and $c_0$ is the constant background acoustic velocity.
We assume that $0<\mu_{\min} \leq \mu \leq \mu_{\max }$ almost everywhere in $\Omega$ for some positive bounds $\mu_{\max }$ and $\mu_{\min }$.

The parameter $k>0$ denotes the (background) wavenumber. It is related to the angular frequency $\omega$ by $k=\omega/c_0$, or equivalently to the temporal frequency $f$ by $k=2\pi f/c_0$. 
In what follows we use mixed boundary conditions. In particular we consider the boundary as $\partial \Omega= \overline{\partial \Omega_{I}}\cup \overline{\partial  \Omega_{N}} $, where $\partial \Omega_{I},\partial \Omega_{N}$ are relatively open and pairwise disjoint subsets of $\partial \Omega$.
The wavefield satisfies the Helmholtz PDE in the domain $\Omega$ as
\begin{equation}
\left[ - \Delta  - k^2 \mu(\bx)\right] u^{(s)}(\bx; k) = 0, \quad \bx \in \Omega.
\label{eqn:helm}
\end{equation}
On $\partial \Omega_{\text{I}}$ we impose an impedance boundary condition, 
\begin{equation}
\left[ \bn(\bx) \cdot \nabla - \imath k \sqrt{\mu(\bx)} \right] u^{(s)}(\bx; k) = p_s(\bx), \quad \bx \in \partial \Omega_I, 
\label{eqn:bcmu}
\end{equation}
where we make the assumption $c(\bx) = c_0$ for $\bx \in \partial \Omega_I$ to simplify
\begin{equation}
\left[ \bn(\bx) \cdot \nabla - \imath k \right] u^{(s)}(\bx; k) = p_s(\bx), \quad \bx \in \partial \Omega_I, 
\label{eqn:bc}
\end{equation}
and Neumann boundary condition on the remaining part of the boundary,
\begin{equation}
\left[ \bn(\bx) \cdot \nabla \right] u^{(s)}(\bx; k) = 0, \quad \bx \in \partial \Omega_N, 
\label{eqn:bcN}
\end{equation}
where $\bn: \partial \Omega \to \R^d$ is the outward facing normal on $\partial \Omega$ and the dot
denotes the standard inner product of vectors in $\R^d$. 
The functions  
\begin{equation}
p_s \in {L^{2}(\partial \Omega_I; \mathbb{R})}, \quad s = 1,\ldots,m,
\label{eqn:src}
\end{equation}
are the boundary sources and they 
are responsible for the excitation of waves. %replacing the need for an incoming wave. 
We use several boundary sources placed on the impedance part of the boundary to illuminate the domain of interest from 
multiple directions. In particular we use $m$ of them assuming they do not overlap according to the condition
\begin{equation}
\mbox{supp}(p_{s_1}) \cap \mbox{supp}(p_{s_2}) = \varnothing, \mbox{ for } s_1 \neq s_2.
\label{eqn:srcsupp}
\end{equation}
We denote the solutions of the boundary value problem \eqref{eqn:helm}--\eqref{eqn:bcN} by $u^{(s)}(\bx; k)$, $s = 1, \ldots,m$ where the superscript denotes the corresponding (top) boundary source. 

The forward problem \eqref{eqn:helm}--\eqref{eqn:bcN} admits a weak (variational) formulation 
\begin{equation}
\int_\Omega \overline{\nabla u^{(s)}} \cdot \nabla {v} \; d \bx  - 
k^2 \int_\Omega \mu\overline{u^{(s)}} v d \bx + 
\imath k \int_{\partial \Omega_I} \overline{u^{(s)}} v d\Sigma = 
\int_{\partial \Omega_I} \overline{p_s} v d\Sigma, 
\label{eqn:weaksom}
\end{equation}
for all $v \in H^1(\Omega)$ and $s = 1,\ldots,m$. The existence and uniqueness of solutions of
\eqref{eqn:weaksom} is guaranteed by the following result.

\begin{theorem}
Given $k \in \R_+:=(0,\infty)$,  $\mu\in L^\infty(\Omega;\R)$ with $0<\mu_{\min} \leq \mu \leq \mu_{\max }$ almost everywhere in $\Omega$, and boundary source $p_s \in {L^{2}(\partial \Omega_I)}$,
the problem \eqref{eqn:weaksom} admits the unique weak solution 
$u^{(s)}(\;\cdot\; ; k) \in H^1(\Omega)$. 
\label{thm:fwdpde}
\end{theorem}
The proof follows the same arguments as in the full impedance case, see for example
\cite{Besov2026, Wald2018}. 
For the sake of completeness, we include a sketch of the proof in the Appendix \ref{app:fwdpde}.
In what follows we will assume that the source functions are real valued.

%===========================================================
\subsection{Operator form of the forward problem and Fr\'{e}chet differentiability}

In this section we introduce an operator theoretic formulation of the forward boundary value problem. 
This formulation is the starting point for the ROM construction, where the operator describing the boundary value problem is projected onto the finite dimensional space generated by the solution snapshots at certain wavenumbers, as described in Section~\ref{sec:projrom}. 
This functional analytic framework is also useful for deriving the Fr\'{e}chet derivative of the wavefield with respect to the wavenumber $k$, which is necessary the data-driven ROM construction.

We denote as $\langle \cdot, \cdot \rangle_{H^1(\Omega)^\prime}$ the dual pairing between the Sobolev space $H^1(\Omega)$ and the 
corresponding dual space of distributions ${H^1(\Omega)}'.$
We define the operators
\begin{equation}
\cS, \cM, \cB : H^1(\Omega) \to {H^1(\Omega)}'
\label{eqn:op3}
\end{equation}
as
\begin{align}
\left\langle \cS f, g \right\rangle_{H^1(\Omega)^\prime}
& = \int_\Omega \overline{\nabla f} \cdot \nabla g d \bx, 
\label{eqn:ops}\\
\left\langle \cM f, g \right\rangle_{H^1(\Omega)^\prime} 
& = \int_{\Omega} \mu\overline{f} g d \bx, 
\label{eqn:opm}\\
\left\langle \cB f, g \right\rangle_{H^1(\Omega)^\prime} 
& = \int_{\partial \Omega_I} \overline{f} g d\Sigma,
\label{eqn:opb}
\end{align}
where $f, g \in H^1(\Omega).$

The source terms are realized as distributions via $P^{(s)} \in H^1(\Omega)^\prime$ with
$$
\left\langle P^{(s)}, g \right\rangle_{H^1(\Omega)^\prime} 
=\int_{\partial \Omega}\overline{p_s} g d\Sigma = 
\int_{\partial \Omega}p_s g d\Sigma
$$
for any $g \in H^1(\Omega)$, assuming that $p_s \in L^{2}(\partial \Omega;\R), \ s=1,...,m. $
Next, we introduce the function
\begin{equation}
F^{(s)} : (k, u) \in \R_+ \times H^1(\Omega) \to {H^1(\Omega)^\prime}, \quad s=1,\ldots,m,
\end{equation}
with
\begin{equation}
F^{(s)}(k, u) = (\cS - k^2 \cM + \imath k \cB) u - P^{(s)}, 
\quad (k, u) \in \R_+ \times H^1(\Omega), 
\quad s=1,\ldots,m.
\label{eqn:opf}
\end{equation}
\begin{remark}
Using the above defined operators \eqref{eqn:ops}--\eqref{eqn:opf} we can equivalently express the weak form of the boundary value problem \eqref{eqn:weaksom}  as a problem in $H^1(\Omega)^\prime$ of finding the wavefield $u^{(s)}(\cdot ; k) \in H^1(\Omega)$ that satisfies
\begin{equation}
(\cS - k^2 \cM + \imath k \cB) u^{(s)}(\cdot ; k) = P^{(s)},
\quad s = 1,\ldots,m. % \text{ in } {H^1(D)}^\prime.
\label{eqn:opform}
\end{equation}
\end{remark}

Expressing the forward boundary value problem distributionally via the representation
\eqref{eqn:opform} allows to compute the Fr\'{e}chet derivative of the solution map $k\mapsto u^{(s)}(\cdot;k)$ 
with respect to the wavenumber $k$ by applying the implicit function theorem 
to $F^{(s)}$. The boundary value problem satisfied by the Fr\'{e}chet derivative of the solution map is given in the following theorem.  

\begin{theorem}
\label{thm:uderiv}
Let $\mu\in L^\infty(\Omega;\R)$ with $0<\mu_{\min} \leq \mu \leq \mu_{\max }$ almost everywhere in $\Omega$. The wavefields $u^{(s)}(\bx ; k)$ satisfying 
\eqref{eqn:helm}--\eqref{eqn:bc} are differentiable with respect to $k$ and their Fr\'{e}chet 
derivatives at $k=k_0$ denoted by $\partial_k u^{(s)}(\bx; k_0) = w^{(s)}(\bx)$, are the weak solutions of the following boundary value problem
\begin{equation}
\left[ -\Delta - k_0^2 \mu(\bx ) \right] w^{(s)}(\bx) = 2 k_0 u^{(s)}(\bx; k_0), 
\quad \bx \in \Omega, \quad s = 1,\ldots,m,
\label{eqn:schrodderiv}
\end{equation}
with mixed boundary conditions
\begin{equation}
\left[ \bn(\bx) \cdot \nabla - \imath k_0 \right] w^{(s)}(\bx) = \imath u^{(s)}(\bx; k_0), 
\quad \bx \in \partial \Omega, \quad s = 1,\ldots,m.
\label{eqn:bcderiv}
\end{equation}
\begin{equation}
\bn(\bx) \cdot \nabla  w^{(s)}(\bx) = 0, 
\quad \bx \in \partial \Omega, \quad s = 1,\ldots,m.
\label{eqn:bcderiv_N}
\end{equation}
\end{theorem}
The proof is an application of the implicit function theorem on $F^{(s)}$ and can be found in Appendix~\ref{app:diff}.

%===========================================================
\subsection{Measurements and the inverse boundary value problem}
\label{sec:measisp}

We collect data corresponding to the solutions of \eqref{eqn:weaksom} at a finite number $n$ of 
distinct wavenumbers
\begin{equation}
0 < k_1 < k_2 < \ldots < k_n,
\end{equation}
since access to a continuous band of frequencies is not possible practically.
We define the \emph{snapshots} of wavefields and their Fréchet derivatives with respect to $k$ as
\begin{equation}
u_j^{(s)}(\bx) = u^{(s)}(\bx; k_j), \quad
\partial_k u_j^{(s)}(\bx) = \partial_k u^{(s)}(\bx; k_j), 
\quad j = 1,\ldots,n, \quad s = 1,\ldots,m,
\label{eqn:usnap}
\end{equation}
We denote the boundary traces of the snapshots on the impedance part of the boundary as
\begin{equation}
\phi_j^{(s)} = \left. u_j^{(s)} \right|_{\partial \Omega_I}, \quad
\partial_k  \phi_j^{(s)} = \left. \partial_k u_j^{(s)} \right|_{\partial \Omega_I}, \quad
j = 1,\ldots,n, \quad s = 1,\ldots,m.
\label{eqn:thetasnap}
\end{equation}
The measurement set used in the inverse problem is therefore
\begin{equation}
\cD = \left\{ \phi_j^{(s)} , \partial_k \phi_j^{(s)}  \right\}_{j=1,\ldots,n; s=1,\ldots,m}.
\label{eqn:data}
\end{equation}
In practical applications it may not be feasible to measure the trace derivative data $\partial_k \phi_j^{(s)}$.  They can instead be approximated by first measuring boundary 
traces $\left. u^{(s)}(\bx; k) \right|_{\partial \Omega_I}$ at wavenumbers near $k_j$
followed by numerical differentiation. We can now formulate the inverse scattering 
problem that we address in this work.

\textbf{Inverse boundary value problem (IBVP)}. Given boundary data \begin{equation}
\cD = \left\{ \phi_j^{(s)} , \partial_k \phi_j^{(s)}  \right\}_{j=1,\ldots,n; s=1,\ldots,m},
\end{equation}
reconstruct the refractive index $\mu\in L^\infty(\Omega;\R)$.

\begin{remark}
For the ROM construction used below, the full pointwise trace data in  \eqref{eqn:data} are not required. 
It is enough to know a finite collection of boundary integrals involving these traces. 
Since we want to keep the statement of the IBVP simple, we formulate the inverse problem in terms of the full data set $\cD$.
\end{remark}
%===========================================================
\subsection{Projection reduced order model}
\label{sec:projrom}
The core of this work is the 
reduced order model obtained by projecting the operators given in \eqref{eqn:op3} onto the ROM space spanned by solution snapshots at the sampling wavenumbers. 
\begin{equation}
\mathcal{X}
 = \text{span} \left\{u_j^{(s)} \right\}_{ j = 1,...,n; \ s = 1,...,m },
\label{eqn:romspace}
\end{equation}
with
\begin{equation}
\dim(\mathcal{X}) = mn,
\label{eqn:dimx}
\end{equation}
provided that the snapshots are linearly independent.
In particular we consider the Galerkin projections of the operators \eqref{eqn:op3} and introduce the ROM stiffness, mass and boundary matrices respectively
\begin{equation}
\bS, \bM, \bB \in \C^{mn \times mn}.
\label{eqn:mat3}
\end{equation}
We denote $mn \times mn$
matrices by bold uppercase letters. Since we are indexing snapshots based on the sampling
wavenumbers and source numbers, we observe that the ROM matrices \eqref{eqn:mat3} have a block structure
consisting of $n \times n$ blocks of size $m \times m$ each, e.g.,
\begin{equation}
\bM = \begin{bmatrix}
\bm_{11} & \bm_{12} & \ldots & \bm_{1n} \\ 
\bm_{21} & \bm_{22} & \ldots & \bm_{2n} \\
\vdots & \vdots & \ddots & \vdots \\
\bm_{n1} & \bm_{n2} & \ldots & \bm_{nn} \\
\end{bmatrix} \in \C^{mn \times mn},
\label{eqn:mats}
\end{equation}
with sub-matrix blocks denoted by bold lower case
\begin{equation}
\bm_{ij} \in \C^{m \times m}, \quad i,j = 1,\ldots,n.
\end{equation}
Similarly, for the stiffness and boundary matrices 
\begin{align}
\bS & = \left[ \bs_{ij} \right]_{i,j=1,\ldots,n}, \quad \bs_{ij} \in \C^{m \times m}, 
\quad i,j = 1,\ldots,n, \label{eqn:matm} \\
\bB & = \left[ \bb_{ij} \right]_{i,j=1,\ldots,n}, \quad \bb_{ij} \in \C^{m \times m}, 
\quad i,j = 1,\ldots,n. \label{eqn:matb}
\end{align}

Using the operator definitions \eqref{eqn:ops}--\eqref{eqn:opb}, and by performing the Galerkin projection of the operators onto the snapshot basis generating the ROM space, the entries of the blocks are given by
\begin{align}
[\bs_{ij}]_{rs} & = \left\langle \cS u_i^{(r)}, u_j^{(s)} \right\rangle_{H^1(\Omega)^\prime}  = 
 \int_\Omega \overline{\nabla u^{(r)}_i} \cdot \nabla u^{(s)}_j d\bx, 
\label{eqn:sij} \\
[\bm_{ij}]_{rs} & = \left\langle \cM  u_i^{(r)}, u_j^{(s)} \right\rangle_{H^1(\Omega)^\prime}  = 
\int_\Omega \mu \overline{u^{(r)}_i} u^{(s)}_j d\bx, 
\label{eqn:mij} \\
[\bb_{ij}]_{rs} & = \left\langle \cB u_i^{(r)}, u_j^{(s)} \right\rangle_{H^1(\Omega)^\prime}  = 
\int_{\partial \Omega_I} \overline{u^{(r)}_i} u^{(s)}_j d\Sigma,
\label{eqn:bij}
\end{align}
where the block indices $i,j=1,\ldots,n$ correspond to the sampling wavenumbers, while the indices $r,s=1,\ldots,m$ correspond to the source/receiver indices within each block.
We obtain immediately that the blocks satisfy
\begin{equation}
\bs_{ij} = \bs^*_{ji}, \quad \bm_{ij} = \bm^*_{ji}, \quad \bb_{ij} = \bb^*_{ji}, \quad
i,j = 1,\ldots,n,
\label{eqn:mat3hermitblock}
\end{equation}
since for all $i,j = 1,\ldots,n$, and $r,s = 1,\ldots,m$, we have
\begin{align}
[\bs_{ij}]_{rs} & = \overline{[\bs_{ji}]}_{sr},  \\
[\bm_{ij}]_{rs} & = \overline{[\bm_{ji}]}_{sr},  \\
[\bb_{ij}]_{rs} & = \overline{[\bb_{ji}]}_{sr}.
\label{eqn:hermitianMatrices}
\end{align}
The above relations imply that the ROM matrices are Hermitian
\begin{equation}
\bS = \bS^*, \quad \bM = \bM^*, \quad \bB = \bB^*.
\label{eqn:mat3hermit}
\end{equation}
Computing the blocks of $\bS$ and $\bM$ from \eqref{eqn:sij}--\eqref{eqn:mij} would require knowledge of the wavefield snapshots in the interior of $\Omega$. 
This volume information is not available in the inverse problem, where only boundary measurements on $\partial\Omega_I$ are available. 
The key property of the ROM however, is that the ROM blocks can be recovered from using only the boundary data $\cD$. 
For that reason we refer to the resulting ROM as data-driven. 
The data-driven construction is described in the next section.

\section{Main results and the method}
\label{sec:mainres}

In this section we present the proposed method for solving the IBVP.  
We first show that the ROM matrices \eqref{eqn:mat3} can be reconstructed exactly from the boundary data \eqref{eqn:data} measured on $\partial\Omega_I$. 
After recovering the data-driven ROM matrices, we build a ROM-based misfit functional that measures the mismatch between the data-driven ROM mass matrix and its modeled counterpart. 
We then solve the IBVP by minimizing the resulting mass-matrix ROM functional.

%===========================================================
\subsection{Data-driven ROM}
The ROM matrices introduced in Section~\ref{sec:projrom} are defined through the inner products of the wavefield snapshots in the interior of the domain. 
However, the weak formulation of the boundary value problem provides identities that allow these matrices to be recovered from measurements on the impedance part of the boundary, $\partial\Omega_I$. 
This data-driven reconstruction of the ROM is the step that makes it usable for solving the IBVP. 
Starting from the measured traces in $\cD$, we form the following boundary integral quantities. 
We first define the blocks
\begin{equation}
\bd_j, \partial_k \bd_j \in \C^{m \times m}, \quad j=1,\ldots,n,
\end{equation}
with entries
\begin{align}
[\bd_j]_{rs} & 
= \int_{\partial \Omega_I} \overline{p_r} u_j^{(s)} d \Sigma
= \int_{\partial \Omega_I} p_r u_j^{(s)} d \Sigma, 
\label{eqn:dblocks} \\
[\partial_k \bd_j]_{rs} & 
= \int_{\partial \Omega_I} \overline{p_r} \partial_k u_j^{(s)} d \Sigma
= \int_{\partial \Omega_I} p_r \partial_k u_j^{(s)} d \Sigma,
\label{eqn:dkdblocks}
\end{align}
with $r,s = 1,\ldots,m$ and $j=1,\ldots,n$, 
since we assume that the sources are real valued, see \eqref{eqn:src}. 
The following reciprocity result follows from the weak formulation of the boundary value problem. 
\begin{proposition}
The data blocks \eqref{eqn:dblocks} satsify the following complex symmetry property
\begin{equation}
\bd_j^T = \bd_j, \quad j = 1,\ldots,n.
\label{eqn:dblocksym}
\end{equation}
\label{prop: complex symmetric data}
\end{proposition}
\begin{proof}
We fix a $j \in \{ 1,2,\ldots,n \}$ and we take the complex conjugate of \eqref{eqn:weaksom}:
\begin{equation}
\int_\Omega \nabla u^{(s)}_j \cdot \overline{\nabla {v}} \; d \bx - 
k_j^2 \int_\Omega\mu  u^{(s)}_j \overline{v} d \bx - 
\imath k_j \int_{\partial \Omega_I} u^{(s)}_j \overline{v} d\Sigma = 
\int_{\partial \Omega_I} {p_s} \overline{v} d\Sigma. 
\label{eqn:weaksoms}
\end{equation}
We then choose $v = \overline{u^{(r)}_j}$, and we obtain
\begin{equation}
\int_\Omega \nabla u^{(s)}_j \cdot \nabla u^{(r)}_j \; d \bx  - 
k_j^2 \int_\Omega  \mu u^{(s)}_j u^{(r)}_j d \bx - 
\imath k_j \int_{\partial \Omega_I} u^{(s)}_j u^{(r)}_j d\Sigma = 
\int_{\partial \Omega_I} {p_s} u^{(r)}_j d\Sigma.
\label{eqn:weaksomsr}
\end{equation}
Now, replacing $s$ with $r$ in \eqref{eqn:weaksoms} and taking the test function
to be $v = \overline{u^{(s)}_j}$, we get
\begin{equation}
\int_\Omega \nabla u^{(r)}_j \cdot \nabla u^{(s)}_j \; d \bx  - 
k_j^2 \int_\Omega \mu u^{(r)}_j u^{(s)}_j d \bx - 
\imath k_j \int_{\partial \Omega_I} u^{(r)}_j u^{(s)}_j d\Sigma = 
\int_{\partial \Omega_I} {p_r} u^{(s)}_j d\Sigma.
\label{eqn:weaksomrs}
\end{equation}
We observe that the left-hand sides of \eqref{eqn:weaksomsr} and \eqref{eqn:weaksomrs} are equal, 
therefore we conclude that
\begin{equation}
[\bd_j]_{sr} = 
\int_{\partial \Omega_I} {p_s} u^{(r)}_j d\Sigma = 
\int_{\partial \Omega_I} {p_r} u^{(s)}_j d\Sigma =
[\bd_j]_{rs}, \quad s,r = 1,\ldots,m,
\label{eqn:dj}
\end{equation}
which implies the complex symmetry \eqref{eqn:dblocksym}.
\end{proof}
The above proposition yields that the derivative blocks \eqref{eqn:dkdblocks}
are also complex-symmetric 
\begin{equation}
[\partial_k \bd_j]^T = \partial_k \bd_j, \quad j = 1,\ldots,n
\label{eqn:dkdblocksym}
\end{equation}
since 
\begin{equation}
[\partial_k \bd_j]_{rs} 
= \int_{\partial \Omega_I} p_r \partial_k u_j^{(s)} d \Sigma
= \left. \partial_k \left[ \int_{\partial \Omega_I} p_r(\bx) u^{(s)}(\bx; k) d \Sigma(\bx) \right] \right|_{k = k_j}.
\end{equation}
We also define the boundary matrix and the derivative boundary blocks 
\begin{equation}
\bB \in \C^{mn \times mn}, \quad \bc_j \in \C^{m \times m}, \quad j=1,\ldots,n,
\end{equation}
with block elements given by
\begin{align}
[\bb_{ij}]_{rs} & 
= \int_{\partial \Omega_I} \overline{u^{(r)}_i} u^{(s)}_j d\Sigma, 
\label{eqn:bblocks} \\
[\bc_{j}]_{rs} &
=  \int_{\partial \Omega_I} \left[- \overline{u^{(r)}_j } \partial_k u^{(s)}_j
+ u^{(s)}_j \overline{\partial_k u^{(r)}_j} \right] d\Sigma,
\label{eqn:cblocks}
\end{align}
with $i,j = 1,\ldots,n$, and $r,s = 1,\ldots,m$. The ROM boundary matrix $\bB$ is Hermitian and
the derivative boundary blocks $\bc_j$ satisfy %are skew-Hermitian
\begin{equation}
\bc_{j}^* = -\bc_{j}, \quad j=1,\ldots,n.
\label{eqn:cblockasym}
\end{equation}

The boundary integral quantities defined above contain all boundary information needed for the data-driven reconstruction of the ROM. 
In particular, the stiffness and mass matrices can be assembled from 
\begin{equation}
\{ \bB, \bc_j, \bd_j, \partial_k \bd_j \}_{j=1,\ldots,n}
\label{eqn:bdryint}
\end{equation}
 without using any interior information of the snapshots. 
Therefore, even though we formulate the IBVP in terms of the trace data $\cD$, the algorithm only requires the boundary integral quantities obtained from these traces. 

%===========================================================
\subsubsection{Data-driven reconstruction of the ROM stiffness and mass matrices}

We now formulate the relations that allow the data-driven reconstruction of the blocks of the ROM mass and stiffness matrices from the boundary data 
\eqref{eqn:data}, measured on $\partial \Omega_I$. 
First we formulate the relations for the off-diagonal blocks.

\begin{proposition}
\label{prop:mij}
The off-diagonal blocks of the mass matrix \eqref{eqn:mij}  $\bm_{ij} \in \C^{m \times m}$, $i,j = 1,\ldots,n$, $i \neq j$, 
are given by
\begin{equation}
\bm_{ij} = \frac{\bd_{i}^* - \bd_{j}}{k^2_i - k^2_j} 
- \imath \frac{\bb_{ij} }{k_j - k_i}.
\label{eqn:ddmij}
\end{equation}
\end{proposition}
\begin{proposition}
\label{prop:sij}
The off-diagonal blocks of the stiffness matrix \eqref{eqn:sij}, $\bs_{ij} \in \C^{m \times m}$, $i,j = 1,\ldots,n$, $i \neq j$, 
are given by
\begin{equation}
\bs_{ij} = 
\frac{k^2_i \bd_{i}^* - k^2_j {\bd_{j}}}{k^2_i - k^2_j}
- \imath \frac{  (k_i k^2_j + k^2_i k_j ) \bb_{ij}}{k^2_j - k^2_i}.
\label{eqn:ddsij}
\end{equation}
\end{proposition}

The proof of the above two proposition can be found in 
Appendix~\ref{app:proofs}.
The diagonal blocks are obtained by taking the limit in $k_i\to k_j$, hence the relations differ from the off-diagonal case. We therefore formulate the relations
in a separate proposition below. The proofs of the following propositions can also be found in 
Appendix~\ref{app:proofs}.

\begin{proposition}
\label{prop:mjj}
The diagonal blocks $\bm_{jj} \in \C^{m \times m}$, $j = 1,\ldots,n$, 
of the mass matrix \eqref{eqn:mij} are given by
\begin{equation}
\bm_{jj} = \frac{1}{2 k_j} \Re ( \partial_k \bd_j )
+ \frac{\imath}{2} \bc_j.
\label{eqn:ddmjj}
\end{equation}
\end{proposition}
\begin{proposition}
\label{prop:sjj}
The diagonal blocks $\bs_{jj} \in \C^{m \times m}$, $j = 1,\ldots,n$, 
of the stiffness matrix \eqref{eqn:sij} are given by
\begin{equation}
\bs_{jj} = \frac{1}{2} \Big(  k_j \Re ( \partial_k \bd_j )+ 2 \Re(\bd_j) \Big) 
+ \frac{\imath k_j^2}{2} \bc_j.
\label{eqn:ddsjj}
\end{equation}
\end{proposition}
Algorithm~\ref{alg:ddrom} summarizes the data-driven computation of the stiffness and mass matrices.

\begin{algorithm}
\caption{Data-driven stiffness and mass matrix computation}
\label{alg:ddrom}
\begin{algorithmic}
\State \textbf{Input:} boundary data 
$\cD = \left\{ \phi_j^{(s)} , \partial_k \phi_j^{(s)}  \right\}_{j=1,\ldots,n; s=1,\ldots,m}$.
\State $\bullet$ Compute the blocks
\begin{align}
[\bb_{ij}]_{rs} & 
= \int_{\partial \Omega_I} \overline{\phi^{(r)}_i} \phi^{(s)}_j d\Sigma, 
\label{eqn:abblocks} \\
[\bc_{j}]_{rs} &
=  \int_{\partial \Omega_I} \left[ -\overline{\phi^{(r)}_j } \partial_k \phi^{(s)}_j
+ \phi^{(s)}_j \overline{\partial_k \phi^{(r)}_j} \right] d\Sigma,
\label{eqn:acblocks} \\
[\bd_j]_{rs} & 
= \int_{\partial \Omega_I} p_r \phi_j^{(s)} d \Sigma, 
\label{eqn:adblocks} \\
[\partial_k \bd_j]_{rs} & 
= \int_{\partial \Omega_I} p_r \partial_k \phi_j^{(s)} d \Sigma,
\label{eqn:adkdblocks}
\end{align}
for $i,j = 1,\ldots,n$, $r,s = 1,\ldots,m$.
\State $\bullet$ Compute the blocks $\bs_{ij} \in \C^{m \times m}$ and $\bm_{ij}$, $i,j = 1,\ldots,n$, 
using formulas \eqref{eqn:ddsij}--\eqref{eqn:ddmjj}.
\State \textbf{Output:} mass and stiffness matrices $\bM$ and $\bS$.
\end{algorithmic}
\end{algorithm}

%===========================================================
%===========================================================
\subsection{Numerical solution of the IBVP vis the ROM based waveform inversion}

A standard way of estimating the refractive index in the Helmholtz equation is conventional full waveform inversion, which is based on fitting the measured data directly.
We consider the nonlinear function that maps a refractive index to the associated trace data, denoted by
\begin{equation}
L^\infty(\Omega;[\mu_{\min},\mu_{\max}])\ni\mu \mapsto \cD[\mu] = \left\{ \phi_j^{(s)}[\mu], \partial_k \phi_j^{(s)}[\mu] \right\}_{j=1,\ldots,n; s=1,\ldots,m}\in (L^2(\partial \Omega_I))^{2\times nm}.
\label{eqn:dataq}
\end{equation}
The conventional way to obtain numerically the solution of the inverse problem is by finding a minimizer of the following FWI functional 
\begin{equation}
\phi_{FWI}(\mu):= \sum_{j=1}^{n}\sum_{s=1}^{m}  \left\{
\int_{\partial \Omega_I} \left|  \phi_j^{(s)} - \phi_j^{(s)}[\mu] \right|^2 d \Sigma+\int_{\partial \Omega_I} \left|  \partial_k\phi_j^{(s)} -\partial_k \phi_j^{(s)}[\mu] \right|^2 d \Sigma\right\},
\label{eqn: FWI functional}
\end{equation}
where $\partial_k \phi_j^{(s)},\phi_j^{(s)}$ denote the measured data.
In practice, the minimization of the functional \eqref{eqn: FWI functional} is performed over a finite dimensional space $\mathcal W,$ so the inverse problem is formulated as finding $\mu^\star$ such that
\begin{align}
    \mu^\star \in \arg \min_{\mathcal W} \phi_{FWI}(\mu)+ \lambda \mathcal R(\mu),
    \label{eqn: FWI}
\end{align}
where $$\mathcal R: \mathcal W\to [0,\infty),$$
is a regulatization functional and $\lambda>0$ is a regularization parameter.

Even though minimizing the FWI functional is a standard approach for solving the IBVP, it is known to suffer from several limitations. 
These difficulties are mainly caused by the  non-convexity and the nonlinear dependence of the objective functional on the refractive index. 
In particular, the FWI may suffer from cycle skipping and sensitivity to the choice of the initial model; see for example \cite{Li2018,Pladys2021} and the references therein. 

As an alternative to solving the IBVP by minimizing the conventional FWI functional, we propose a misfit functional based on data-driven ROMs. 
Using ROMs in an optimzation framework is motivated by previous works on inverse problems for time-domain wave propagation and by related ROM-based methods in the Schrödinger setting, where imporvements in convexity and the quality of reconstruction have been observed see \cite{Tataris2025,Tataris2022,Borcea2020}.
In this work we propose the use of the ROM mass matrix for optimization and we thus define the ROM misfit functional
\begin{align}
    \phi_{ROM}(\mu):=\frac{1}{2}\|\bM^\text{meas}-\bM(\mu)\|_F^2,
\end{align}
where $\bM^\text{meas}$ is the measured data-driven ROM mass matrix, $\bM(\mu)$  is the ROM mass matrix depending on the modelling parameter $\mu $, and $\|\cdot\|_F$ denotes the Frobenius norm. Therefore, we approach the solution of the IBVP via solving the ROM based FWI problem which is to find 
\begin{align}
    \mu^\star \in \arg \min_{\mathcal W} \phi_{ROM}(\mu)+ \lambda \mathcal R(\mu),
    \label{eqn:ROM fwi}
\end{align}
given again as before a regularization functional and a regularization parameter, $\mathcal R,\lambda$, respectively.
Showing the existence of minimizers of the above optimization problem can be worked using the tools in \cite{Tataris2025_variationalLS}. 

\subsubsection{Noise in the data and regularization of the ROM Mass matrix}
In this subsection we discuss the way our ROM method deals with noise in the measurement and we present our regularization strategy.
Since the ROM matrices are data driven, i.e. they are assembled from (noisy) boundary data, they may no longer be Hermitian or positive definite. 
We therefore pre-process the noisy ROM matrices before using them in the inversion. 
We assume that the noisy data are realized as
\begin{equation}
\cD^{\text{\scriptsize meas}} = \left\{ 
\phi_j^{\text{\scriptsize meas},(s)} = \phi_j^{(s)} + \xi_j^{(s)}, 
\partial_k \phi_j^{\text{\scriptsize meas},(s)} = \partial_k \phi_j^{(s)} + \chi_j^{(s)} 
\right\}_{j=1,\ldots,n; s=1,\ldots,m},
\label{eqn:datan}
\end{equation}
where the terms $\xi_j^{(s)}$ and $\chi_j^{(s)}$ model the noise in the 
the boundary traces.
With noisy measurements it is possible that the small eigenvalues of the mass matrix $\bM^{\text{\scriptsize meas}}$ 
may become negative.
For that reason we propose to modify the mass matrix via a spectral projection.

The mass matrix can be written as
\begin{equation}
\bM^{\text{ meas}} = \bZ_\bM \bLambda_\bM \bZ_\bM^*,
\label{eqn:eigens}
\end{equation}
where the eigenvalues in the diagonal $\bLambda_\bM = \text{diag} \left( \lambda^\bM_1, \lambda^\bM_2, \ldots, \lambda^\bM_{mn} \right)$ 
are in a decreasing order as $\lambda^\bM_1 \geq \lambda^\bM_2 \geq \ldots \geq \lambda^\bM_{mn}$. 
The columns of $\bZ_\bM  \in \C^{mn \times mn}$ are the corresponding eigenvectors of 
$\bM^{\text{\scriptsize meas}}$. Note that due to the presence of noise in 
$\cD^{\text{\scriptsize meas}}$, it is possible for some eigenvalues in \eqref{eqn:eigens}
to be negative.
We therefore truncate the negative eigenvalues and we define the index of the smallest non-negative eigenvalue of the mass matrix
\begin{align}
    r_{\mathbf{M}}:=\max\{r: \lambda_r\geq 0, \ 1\leq r\leq mn\}
    \label{eqn: rel r}
\end{align}
We denote by $\bZ_\bM^r \in \C^{mn \times r_\bM}$ the sub-matrix of $\bZ_\bM$ containing its
first $r_\bM$ columns. Then, the corresponding stable subspace is 
\begin{equation}
\cZ_\bM^r = \text{colspan}(\bZ_\bM^r),
\end{equation}
with the corresponding spectral projector
\begin{equation}
\bP_\bM^r = \bZ_\bM^r \big( \bZ_\bM^r \big)^*.
\label{eqn:projsr}
\end{equation}
Note that $\bP_\bM^n = \bI_{mn}$, i.e., no projection is needed when $r = mn$.

Once the stable subspace is computed, the modified objective ROM based FWI functional becomes
\begin{equation}
\phi_{ROM}^r(\mu) = \frac{1}{2}\big\|\bP_\bM^r(\bM^\text{meas.}-\bM^\text{meas.}(\mu)) \bP_\bM^r\|_F^2.
\label{eqn:funsr}
\end{equation}

%While the nature of the noise models is not essential to the discussion here, 

\subsubsection{Search space and optimization}
As we already mentioned above, we are going to search for a solution  of the IBVP in a finite-dimensional search space 
\begin{equation}
\mathcal W = \text{span} \{ \eta_1(\bx), \ldots, \eta_N(\bx) \},
\end{equation}
with dimension $N < mn (mn + 1) /2$. Therefore the trial refractive index has the form
\begin{equation}
\widetilde\mu (\bx; \by) = \sum_{l = 1}^{N} y_l \eta_l(\bx),
\label{eqn:qxy}
\end{equation}
for some real coefficients $ (y_l)^{N}_{l=1}$. 
For that reason, we use Tikhonov-like regularization of the form
\begin{equation}
\cR(\widetilde\mu(\cdot;\by)) = \| \by \|_2^2
\end{equation}
and the regularization parameter will be chosen adaptively.

We use the Gauss-Newton method to solve Both the ROM based FWI \eqref{eqn:ROM fwi}, and the conventional one \eqref{eqn: FWI}. 
The Gauss-Newton method is summarized in Algorithm~\ref{alg:gn} that follows. In case of noiseless data, we set $r_\bM = r_\bS = n$. 

\begin{algorithm}
\caption{Gauss-Newton method for solving ISP via regularized ROM mifit minimization}
\label{alg:gn}
\begin{algorithmic}
\State \textbf{Input:} Sampling wavenumbers $0 < k_1 < k_2 < \ldots < k_n$ and the
corresponding measured boundary data $\cD^{\text{\scriptsize meas}}$,
%$\cD = \left\{ \phi_j^{(s)} , \partial_k \phi_j^{(s)}  \right\}_{j=1,\ldots,n; s=1,\ldots,m}$,
initial guess for the  coefficients of the refractive index $\by^{(0)} \in \R^N$, maximum number of iterations
$n_{\text{\scriptsize iter}}$, adaptive regularization parameter $\gamma \in (0, 1)$.
\For{$i = 1,2,\ldots,n_{\text{\scriptsize iter}}$}
\State $\bullet$ Reconstruct the mass matrix $\bM^{\text{\scriptsize meas}}$ using algorithm~\ref{alg:ddrom} from data $\cD^{\text{\scriptsize meas}}$. 
\State $\bullet$  Compute the eigen-decomposition 
\eqref{eqn:eigens} of  $\bM^{\text{\scriptsize meas}}$ 
\State $\bullet$ Find $r = r_\bM$ via relation \eqref{eqn: rel r}, the basis for the stable subspace
$\bZ_\bM^r$ and the 

spectral projector $\bP_\bM^r$ as in relation \eqref{eqn:projsr};
\begin{enumerate}
\item Solve the forward problems \eqref{eqn:helm}--\eqref{eqn:bcN} and 
\eqref{eqn:schrodderiv}--\eqref{eqn:bcderiv} with $\mu = \widetilde\mu \left(\cdot; \by^{(i-1)} \right)$,
for all sampling wavenumbers to generate modeled boundary data $\cD^{(i-1)}$;
\item
Using Algorithm~\ref{alg:ddrom} compute the modeled ROM mass matrix $\bM^{(i-1)}$ from $\cD^{(i-1)}$  and the residual 
$$\br^{(i-1)} =\big( \bP_\bM^r (\bM^{\text{\scriptsize meas}} - \bM^{(i-1)}) \bP_\bM^r \big).$$

\item Compute the Jacobian
\begin{equation}
\bJ^{(i)} = \nabla_\by \phi_{ROM} \left( \widetilde\mu \left( \cdot; \by^{(i-1)} \right) \right).
\end{equation}
\item Calculate the singular values 
$\sigma_1^{(i)} \geq \sigma_2^{(i)} \geq \ldots \geq \sigma_N^{(i)}$
of $\bJ^{(i)}$ and select the Tikhonov regularization parameter as
\begin{equation}
\lambda^{(i)} = \left( \sigma^{(i)}_{\lfloor \gamma N \rfloor} \right)^2.
\label{eqn:muadap}
\end{equation}
\item Compute the update direction
\begin{equation}
\bz^{(i)} = - \Re\left[ \left(  \left( \bJ^{(i)} \right)^* \bJ^{(i)} + \lambda^{(i)} \bI_N \right)^{-1} 
\left( \bJ^{(i)} \right)^* \br^{(i)} \right].
\end{equation}
\item Find the step length via \textit{line search}
\begin{equation}
\alpha^{(i)} = \mathop{\text{argmin}}\limits_{\alpha \in [0, \alpha_{\max}]}
\phi_{ROM} \left( \widetilde \mu \left( \cdot; \by^{(i-1)} + \alpha \bz^{(i)} \right) \right).
\end{equation}
\item Update 
\begin{equation}
\by^{(i)} = \by^{(i-1)} + \alpha^{(i)} \bz^{(i)}.
\end{equation}
\end{enumerate}
\EndFor
\State \textbf{Output:} refractive index estimate
$\mu^{\text{\scriptsize est}} = \widetilde\mu \left(\cdot; \by^{(n_{\text{\scriptsize iter}})} \right)$.
\end{algorithmic}
\end{algorithm}

The regularization parameter is chosen adaptively based on the singular values of the Jacobian. 
The singular values are arranged in decreasing order, and the parameter $\gamma\in(0,1)$ determines the  regularization strength. In view of relation \eqref{eqn:muadap} the smaller the $\gamma$ more regularization is added.
\section{Numerical Results}
\label{sec:num}
In this section we present the numerical results of the proposed method. We begin comparing numerically our proposed ROM based FWI to the conventional FWI method first on noiseless data and then continue with noisy data. 
The numerical experiments we present here are based on two classic seismic imaging benchmarks, the Camembert model and the Marmousi model.
For the numerical solution of the forward boundary value problem and the computation of the Frechét derivative of the wavefields with respect to $k$, we use the
Matlab PDE toolbox on a triangular mesh with mesh size $h>0$. 
In all experiments, we use a 2D rectangular domain $\Omega$. Also, at the top edge of the domain we impose impedance boundary condition and homogeneous Neumann conditions at the bottom and lateral edges. As we already mentioned, the sources are placed on the top (impedance) part of the boundary, and have the form
\begin{equation}
p_s(\bx) = \left\{
\begin{tabular}{ll}
1, & if $\quad \dfrac{s-1}{m} + h \leq x_1 \leq \dfrac{s}{m} - h$, \\
0, & otherwise,
\end{tabular}
\right. \quad s = 1,\ldots,m,
\label{eqn:srcnum}
\end{equation}
so that they do not overlap.
\subsection{Camembert model: noiseless reconstruction \label{subsec:noiseless camembert}}

The first numerical example is the Camembert model, a classical seismic imaging benchmark, where the goal is to reconstruct a circular inclusion near the center of an acoustic domain.
This example is notoriously hard for the conventional FWI in a reflection-type acquisition geometry, where the sources and measurements are located on the same side of the domain.
In this configuration, the energy emitted by the sources is mostly concentrated near the upper part of the inclusion, while the lower part is illuminated weakly.
As a result, reconstructing the full inclusion from boundary measurements on the top side is difficult for direct data-fitting methods like the conventional FWI.
In this subsection we compare our proposed ROM based FWI method to the conventional one when we have access to noiseless data.

\begin{figure}
    \centering

    \begin{subfigure}{\linewidth}
        \centering
        \includegraphics[width=\linewidth]{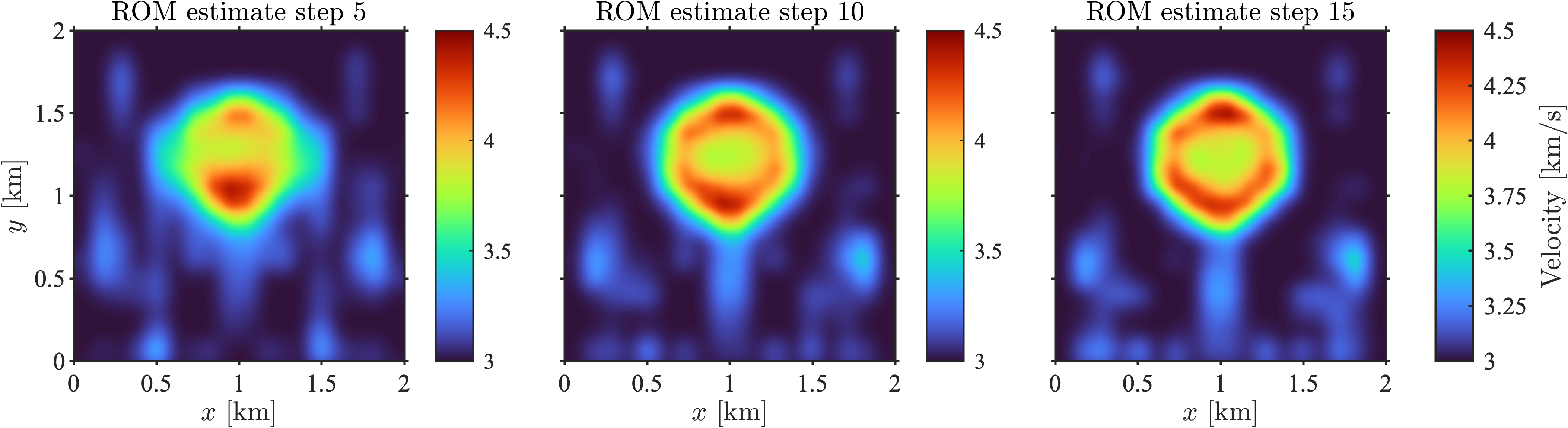}
        \caption{ROM-based FWI estimates.}
        \label{fig:camem_rom}
    \end{subfigure}

    \vspace{0.4cm}

    \begin{subfigure}{\linewidth}
        \centering
        \includegraphics[width=\linewidth]{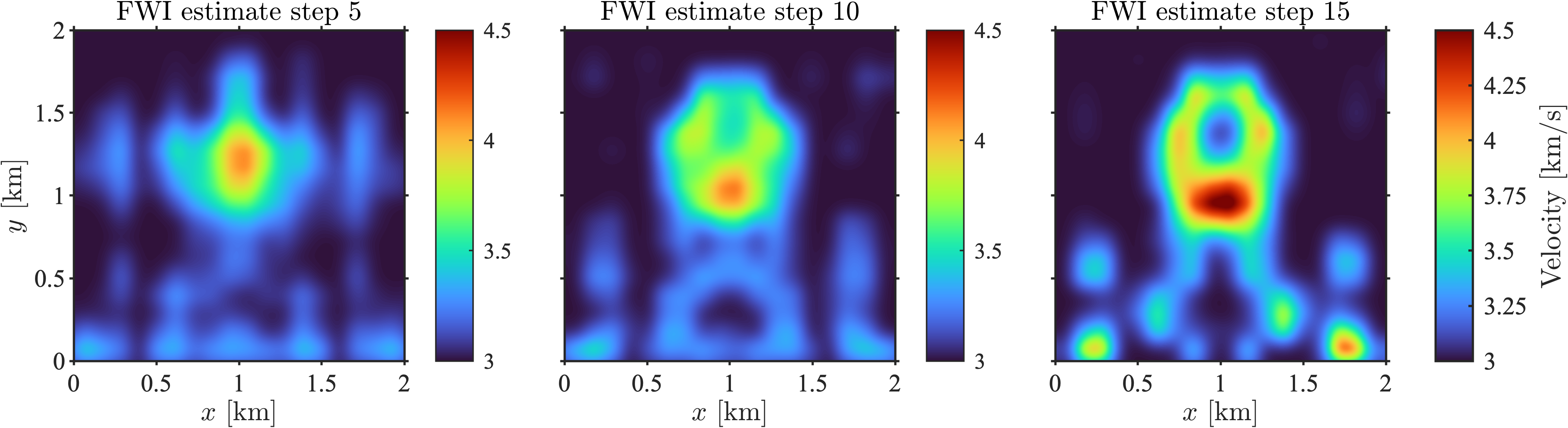}
        \caption{Conventional FWI estimates.}
        \label{fig:camem_fwi}
    \end{subfigure}

    \caption{Velocity estimates corresponding to the ROM-based and conventional FWI methods using noiseless data.}
    \label{fig:camem_comparison}
\end{figure}

In this numerical experiment, we use a square domain of size $2\times 2$ km. 
\begin{figure}
    \centering
    \includegraphics[width=0.5\linewidth]{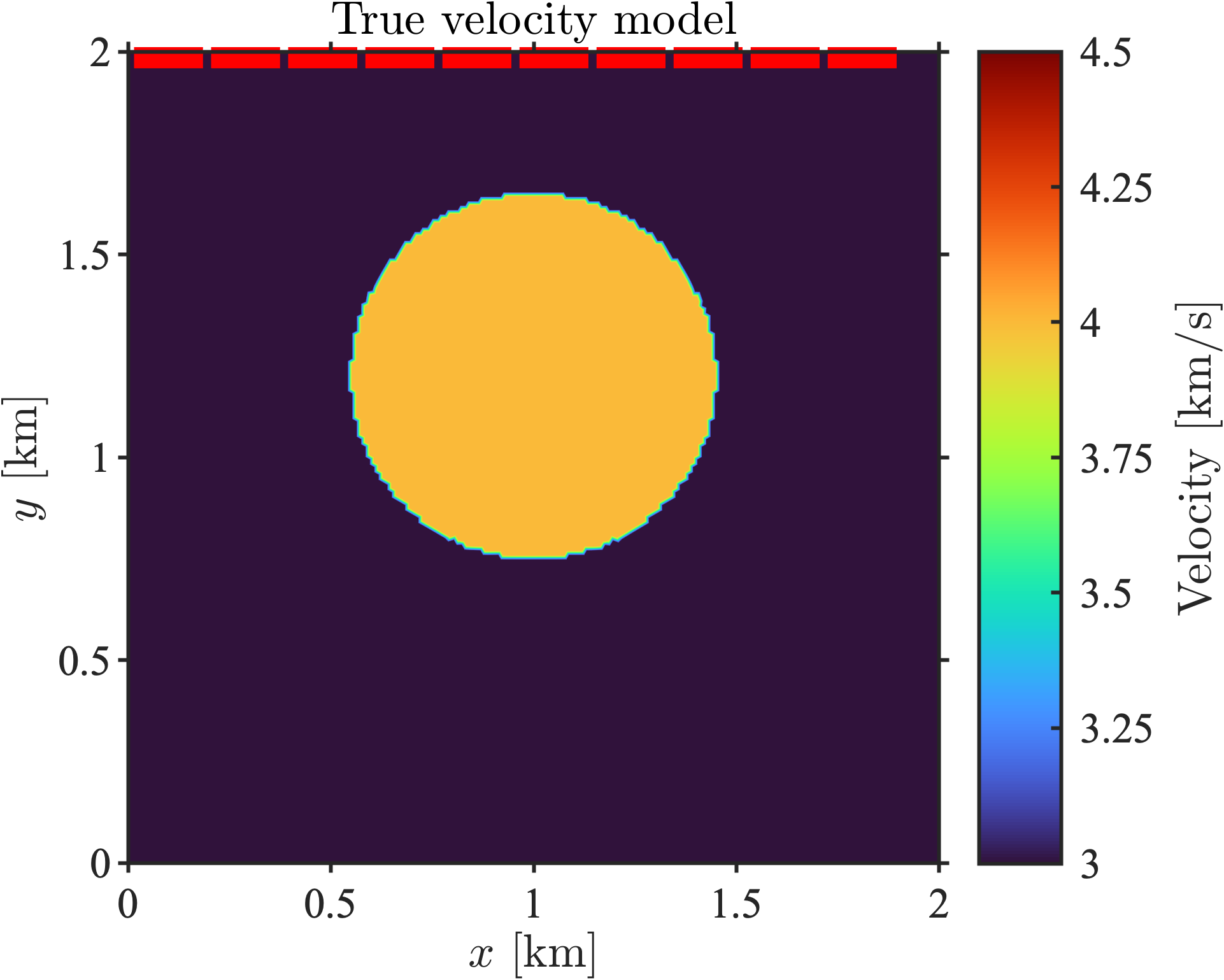}
    \caption{Camembert velocity model. The sources are visualized also by the red bars (windows).}
    \label{fig:camer_model}
\end{figure}
We also use 28 frequencies in the band 
\begin{align}
    [f_{\min},f_{\max}]=[2,10]\ {\rm Hz}.
\end{align}
The background acoustic velocity is
$$c_0=3\ {\rm km/s}.$$
We place a circular inclusion of radius $r=450$ m, centered at $(1,1.2)$ km, with acoustic velocity
$$
c=4\ {\rm km/s}.
$$
Therefore, the corresponding refractive index is
$$
\mu=\left(\frac{c_0}{c}\right)^2
$$
inside the inclusion and $\mu=1$ in the background. Ultimately, our algorithm tries to reconstruct the refractive index. The true model is shown in figure \eqref{fig:camem_rom}.
Since the wavenumber is related to the frequency and the background velocity via
$$
k=\frac{2\pi f}{c_0},
$$
the frequency band $[2,10]$ Hz corresponds to the wavenumber interval
$$
[k_{\min},k_{\max}]
=
\left[
\frac{2\pi f_{\min}}{c_0},
\frac{2\pi f_{\max}}{c_0}
\right]
\approx
[4.19,20.94]\ {\rm km}^{-1}.
$$
For the excitation of waves we use $m=10$ sources of the form \eqref{eqn:srcnum}.
We perform 15 Tikhonov regularized Gauss-Newton iterations using a constant initial model as shown in figures. The search space used for the optimization consists of 400 Gaussian basis functions.  
Figure \ref{fig:camem_rom} compares the results obtained by our proposed ROM based method, corresponding to minimizing \eqref{eqn:ROM fwi}, and the conventional FWI method which corresponds to minimizing \eqref{eqn: FWI} are shown in figure \ref{fig:camem_fwi}. In particular we show the comparison between the reconstruction results of the two methods after the 5 10 and 15 steps of the Gauss-Newton iteration. 
We can see that in this example the ROM based FWI method outperforms the conventional FWI as the later reconstructs an inclusion with strong artifacts features and wrong interior.
\subsection{Camembert model: reconstruction with noise in the data}

In this section, we compare the proposed ROM-based FWI approach to the conventional FWI in the presence of noise in the data.
The numerical setup is the same as in the noiseless Camembert experiment of Subsection~\ref{subsec:noiseless camembert}, except that the data now contain noise.

We first generate noiseless synthetic data $\cD$ corresponding to the true refractive index $\mu^{\text{\scriptsize true}}$ by  solving the boundary value problems \eqref{eqn:helm}–\eqref{eqn:bcN} and \eqref{eqn:schrodderiv}–\eqref{eqn:bcderiv} numerically as described previously.
Second, for simplicity we do not follow precisely the noise model in \eqref{eqn:datan}. We instead add noise directly to the blocks $\bb_{ij}$, $\bc_j$, $\bd_j$, and $\partial_k\bd_j$, for $i,j=1,\ldots,n$ and we obtain $\bb_{ij}^{\text{\scriptsize noisy}}$, $\bc_j^{\text{\scriptsize noisy}}$, $\bd_j^{\text{\scriptsize noisy}}$, and $\partial_k\bd_j^{\text{\scriptsize noisy}}$.
In particular, the noise added to each entry of the four families of blocks is complex Gaussian, with independent real and imaginary parts following identical normal distributions with zero mean. The noise is scaled such that
\begin{equation}
\begin{split}
\frac{\sum\limits_{j=1}^{n} \| \bd_j^{\text{\scriptsize noisy}} - \bd_j \|_F^2}
{\sum\limits_{j=1}^{n} \| \bd_j \|_F^2}  & = 
\frac{\sum\limits_{j=1}^{n} \| \partial_k \bd_j^{\text{\scriptsize noisy}} - \partial_k \bd_j \|_F^2}
{\sum\limits_{j=1}^{n} \| \partial_k \bd_j \|_F^2} \\
& = \frac{\sum\limits_{i \neq j} \| \bb_{ij}^{\text{\scriptsize noisy}} - \bb_{ij} \|_F^2 +
\sum\limits_{j=1}^n \| \bc_{j}^{\text{\scriptsize noisy}} - \bc_{j} \|_F^2}
{\sum\limits_{i \neq j} \| \bb_{ij} \|_F^2 + \sum\limits_{j=1}^{n} \| \bc_{j} \|_F^2} = 
\varepsilon_{\text{\scriptsize noise}}^2,
\end{split}
\end{equation}
where $\varepsilon_{\text{\scriptsize noise}}$ is the desired noise level.

For the conventional FWI method we use the same noise level. In particular, after generating the synthetic boundary traces we add independent complex Gaussian noise directly to the measured trace data and their normal derivatives. The corresponding standard deviations are chosen to satisfy
\begin{equation}
\begin{aligned}
&\frac{
\displaystyle\sum_{j=1}^{n}\sum_{s=1}^{m}
\left\|\phi_j^{\mathrm{noisy},(s)}-\phi_j^{(s)}\right\|_{L^2(\partial\Omega_I)}^2
}{
\displaystyle\sum_{j=1}^{n}\sum_{s=1}^{m}
\left\|\phi_j^{(s)}\right\|_{L^2(\partial\Omega_I)}^2
}
 =
\frac{
\displaystyle\sum_{j=1}^{n}\sum_{s=1}^{m}
\left\|\partial_k\phi_j^{\mathrm{noisy},(s)}
-\partial_k\phi_j^{(s)}\right\|_{L^2(\partial\Omega_I)}^2
}{
\displaystyle\sum_{j=1}^{n}\sum_{s=1}^{m}
\left\|\partial_k\phi_j^{(s)}\right\|_{L^2(\partial\Omega_I)}^2
}
=\varepsilon_{\mathrm{noise}}^2.
\end{aligned}
\end{equation}

For the numerical experiments below we take $\varepsilon_{\text{\scriptsize noise}} = 2.5 \cdot 10^{-2}$ 
corresponding to adding $2.5\%$ noise. %The blocks are then symmetrized or antisymmetrized,  as appropriate, to satisfy \eqref{eqn:mat3hermitblock}, \eqref{eqn:cblockasym}, \eqref{eqn:dblocksym}  and \eqref{eqn:dkdblocksym}. 
The blocks are then used to compute $\bM^{\text{\scriptsize meas}}$  using formulas \eqref{eqn:ddmjj}. 
We can see that, even in the presence of noise, the ROM-based FWI method outperforms conventional FWI, as the latter reconstructs a distorted inclusion with strong artifacts and an incorrect interior velocity distribution.
\begin{figure}
    \centering

    \begin{subfigure}{\linewidth}
        \centering
        \includegraphics[width=\linewidth]{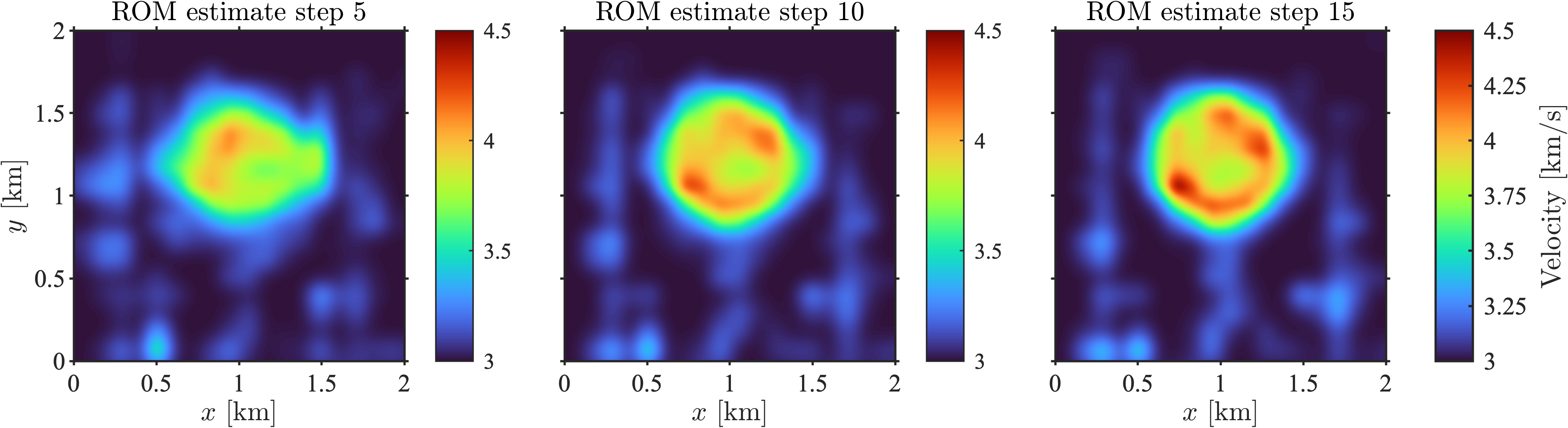}
        \caption{ROM-based FWI estimates.}
        \label{fig:camem_noise_rom}
    \end{subfigure}

    \vspace{0.4cm}

    \begin{subfigure}{\linewidth}
        \centering
        \includegraphics[width=\linewidth]{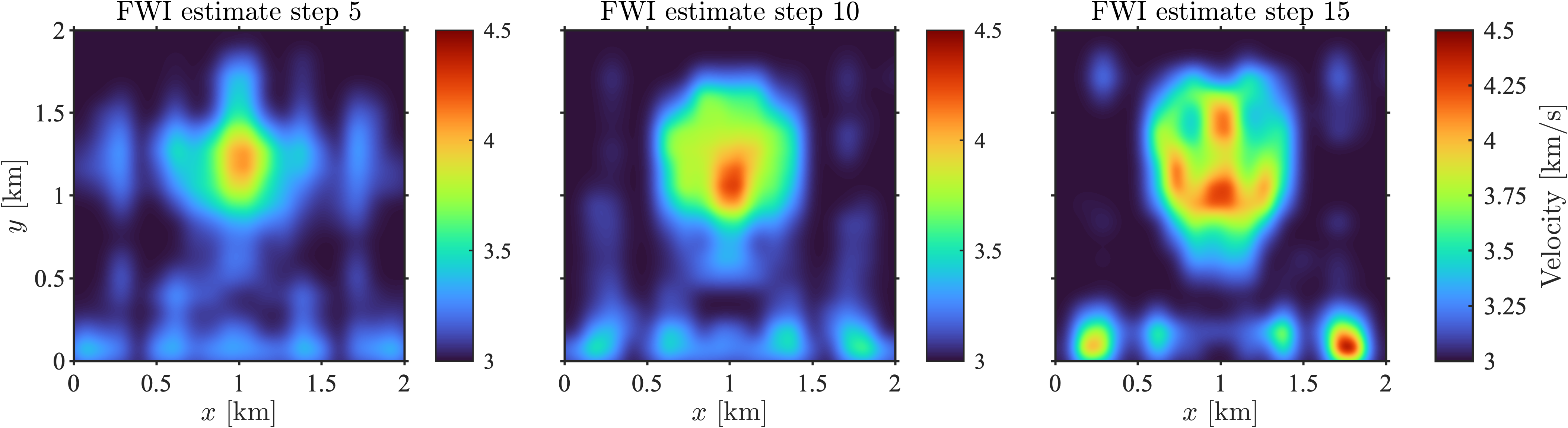}
        \caption{Conventional FWI estimates.}
        \label{fig:camem_noise.fwi}
    \end{subfigure}

    \caption{Velocity estimates corresponding to the ROM-based and conventional FWI methods using data that contain noise.}
    \label{fig:camem_comparison}
\end{figure}
\subsection{Marmousi Model: noiseless reconstuction}
\begin{figure}[!htbp]
    \centering
    \includegraphics[width=0.8\linewidth]{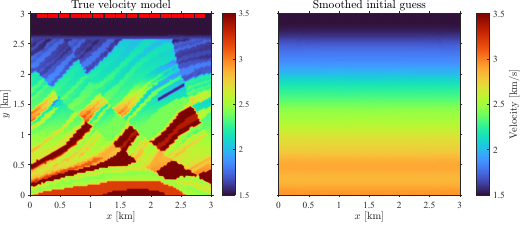}
    \caption{True acoustic velocity model for the Marmousi benchmark and initial gues (from left to right).}
    \label{fig:marm_model}
\end{figure}

\begin{figure}[!htbp]
    \centering

    \begin{subfigure}{\linewidth}
        \centering
        \includegraphics[width=\linewidth]{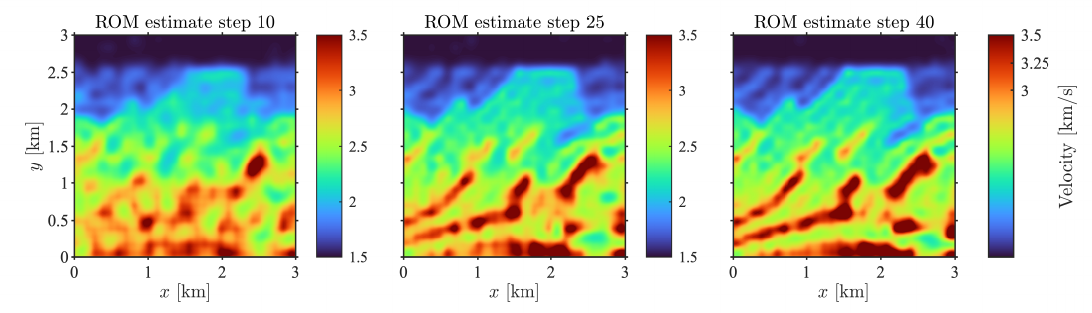}
        \caption{ROM-based FWI estimates.}
        \label{fig:marm_rom}
    \end{subfigure}

    \vspace{0.4cm}

    \begin{subfigure}{\linewidth}
        \centering
        \includegraphics[width=\linewidth]{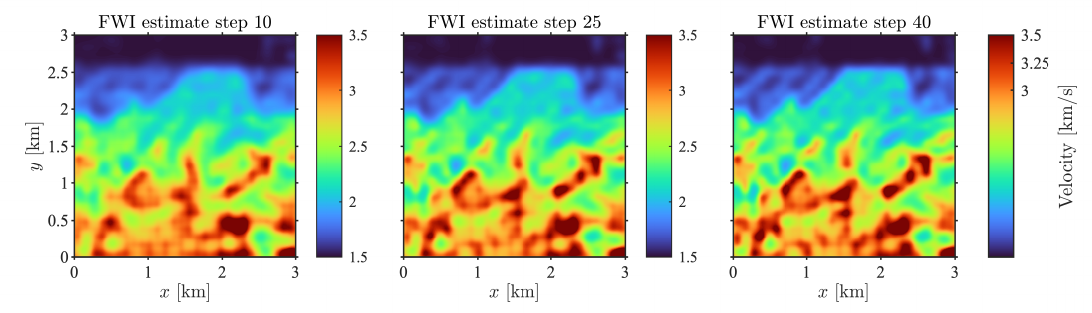}
        \caption{Conventional FWI estimates.}
        \label{fig:marm_fwi}
    \end{subfigure}

    \caption{Velocity estimates corresponding to the ROM-based and
    conventional FWI methods for the Marmousi model using noiseless data.}
    \label{fig:marm_comparison}
\end{figure}

The Marmousi model is another classical seismic imaging benchmark. Here the difficulty in the reconstruction arises from the the sharp transitions in the acoustic velocity throughout the domain. In this subsection we compare our proposed ROM based FWI method to the conventional one when we have access to noiseless data.
The domain has size 3X3 km and is shown on the right in figure \ref{fig:marm_model}.
Here, the background velocity us
$$ c_0=1.5 \text{ km/s}.$$
In this experiment we use $20$ frequencies in the band
\begin{align*}
    [f_\text{min},f_\text{max}]=[3.3,10] \text{ Hz.}
\end{align*}
This frequency band therefore correpsonds to a wavenumber band
$$
[k_{\min},k_{\max}]
=
\left[
\frac{2\pi f_{\min}}{c_0},
\frac{2\pi f_{\max}}{c_0}
\right]
\approx
[,]\ {\rm km}^{-1}.
$$
We also use $m=15$ sources of the form \eqref{eqn:srcnum}. The search space used for optimization consists of 900 Gaussian basis functions. 
We perform 40 Tikhonov regularized Gauss-Newton iterations using the initial model shown in Figure~\ref{fig:marm_model}.
Figure~\ref{fig:marm_comparison} compares the reconstruction results obtained by our proposed ROM-based FWI method and conventional FWI after 10, 25 and 40 Gauss-Newton iterations.
We can see that the ROM-based FWI method significantly outperforms conventional FWI, as it successfully reconstructs the deeper structures of the Marmousi model and provides an acoustic velocity distribution that closely matches the true one.
In contrast, conventional FWI produces oscillatory artifacts and fails to reconstruct the deeper structures accurately, indicating cycle-skipping.

\section{Conclusions and Outlook}

In this paper we introduced a new ROM-based FWI method for solving
an inverse boundary value problem for the Helmholtz equation.
We showed that the ROM matrices can be reconstructed directly
from boundary measurements and used as input for nonlinear optimization.
In particular, we introduced a misfit functional based on the ROM mass
matrix. The entries of this matrix contain inner products of the
solution snapshots weighted by the unknown refractive index.
This makes the mass matrix a natural choice for estimating the
refractive index through optimization.
We tested the proposed method on two challenging seismic imaging
benchmarks, namely the Camembert and Marmousi models.
In both cases, the ROM-based method provided better reconstructions
than conventional FWI, showing the potential of this approach
for wave-based imaging.
There are several interesting directions for future research.
One possibility is to use variants of the Lanczos algorithm
together with data assimilation techniques to develop linearized
inversion methods based on the reconstructed ROM.
Another important direction is the application of the method to
more realistic seismic imaging problems.
For this purpose, neural networks could be used to complete
the boundary measurements needed for constructing the ROM,
which may not be fully available in practical acquisition settings.
\section{Proofs}
\label{app:proofs}

\begin{proof}[Proof of Proposition \ref{prop:mij}]
From the weak formulation of the forward boundary value problem \eqref{eqn:weaksom} with $k=k_i$ we get
\begin{align}
    \int_\Omega \overline{\nabla u^{(r)}_i} \cdot \nabla {v} \; d \bx  - 
k^2_i \int_\Omega \mu \overline{u^{(r)}_i} v d \bx + 
\imath k_i \int_{\partial \Omega_I} \overline{u^{(r)}_i} v d\Sigma = 
\int_{\partial \Omega_I} \overline{p_r} v d\Sigma,
\end{align}
for $r = 1,\ldots,m$.
We take $v=u^{(s)}_j$, $s = 1,\ldots,m$, as a test function for $i \neq j$, we use 
\eqref{eqn:sij}--\eqref{eqn:mij}, \eqref{eqn:dj} and \eqref{eqn:bblocks} to get
\begin{align}
[\bs_{ij}]_{rs}-k^2_i  [\bm_{ij}]_{rs}+\imath  k_i [\bb_{ij}]_{rs}= [\bd_j]_{rs}.
\label{eqn:App-romm1}
\end{align}
We also take $k = k_j$ and we get similarly
\begin{align}
[\bs_{ji}]_{sr}-k^2_j  [\bm_{ji}]_{sr}+\imath  k_j [\bb_{ji}]_{sr}= [\bd_i]_{sr}.
\label{eqn:App-romm1a}
\end{align}
%By proposition \eqref{prop: complex symmetric data} we obtain for the right hand side
%\begin{align}
 %   [\bs_{ji}]_{sr}-k^2_j  [\bm_{ji}]_{sr}+\imath  k_j [\bb_{ji}]_{sr}= [\bd_i]_{rs}.
%\end{align}
We take the complex conjugate of \eqref{eqn:App-romm1a} and using \eqref{eqn:mat3hermitblock} we obtain
\begin{align}
[\bs_{ij}]_{rs}-k^2_j  [\bm_{ij}]_{rs}-\imath  k_j [\bb_{ij}]_{rs}= \overline{[\bd_i]}_{sr}.
\label{eqn:App-romm2}
\end{align}
Subtracting \eqref{eqn:App-romm2} from \eqref{eqn:App-romm1} we get
\begin{align}
(k^2_j - k^2_i) [\bm_{ij}]_{rs} + \imath ( k_i + k_j ) [\bb_{ij}]_{rs} 
= [\bd_j]_{rs} - \overline{[\bd_i]}_{sr},
\end{align}
which leads us to
\begin{align}
[\bm_{ij}]_{rs} = \frac{\overline{[\bd_{i}]}_{sr} - [\bd_{j}]_{rs}}{k^2_i - k^2_j} 
- \imath \frac{[\bb_{ij}]_{rs} }{k_j - k_i}, \quad r,s=1,...,m, \quad i \neq j.
\label{eqn:mijrs}
\end{align}
In Propositon~\ref{prop: complex symmetric data} we showed that the matrices $\bd_{i}$ are complex-symmetric
\begin{align}
\overline{[\bd_{i}]}_{sr} = \overline{[\bd_{i}]}_{rs}, \quad r, s = 1,\ldots,m, 
\end{align}
thus
\begin{align}
\overline{\bd_{i}} = \overline{\bd_{i}}^T=\bd_{i}^*, \quad i = 1, \ldots, n.
\label{eqn:bdis}
\end{align}
Therefore, equation \eqref{eqn:mijrs} becomes
\begin{align}
\bm_{ij} = \frac{\bd_{i}^* - \bd_{j}}{k^2_i - k^2_j} 
- \imath \frac{\bb_{ij} }{k_j - k_i}, \quad i \neq j.
\end{align}
\end{proof}

\begin{proof}[Proof of Proposition \ref{prop:mjj}]
To derive the formulas for reconstruct the diagonal blocks of the mass matrix we first write
%Given a fixed $i$ and by abusing notation (with $j\to i$ we mean $k_j\to k_i$)
\begin{align}
\bm_{ii}=\lim_{k_j \to k_i}\frac{\bm_{ij}+\bm_{ji}}{2}.
\label{eqn:miilim}
\end{align}
We also split the blocks of the mass matrix into the first order and the rank-2 term
as
$\bm_{ij}=\bm_{ij}^{(1)} + \bm_{ij}^{(2)}$, where
\begin{align}
\bm_{ij}^{(1)} = \frac{\bd_{i}^* - \bd_{j}}{k^2_i - k^2_j}, 
\label{eqn:mij1}
\end{align}
and
\begin{align}
\bm_{ij}^{(2)} =  -\imath \frac{\bb_{ij}}{k_j-k_i}.
\label{eqn:mij2}
\end{align}
To compute the limit \eqref{eqn:miilim} we first consider the contribution of the first order term \eqref{eqn:mij1}. 
Using the symmetry of the data matrix \eqref{eqn:bdis}, we obtain
\begin{align}
    \left[\bm_{ij}^{(1)} \right]_{rs} + \left[ \bm_{ji}^{(1)} \right]_{rs} & = 
    \frac{\overline{[\bd_{i}]}_{rs} - [\bd_{j}]_{rs}}{k^2_i - k^2_j} +  
    \frac{\overline{[\bd_{j}]}_{rs} - [\bd_{i}]_{rs}}{k^2_j - k^2_i} \\
    & = 
    \frac{[\bd_{j}]_{rs}-\overline{[\bd_{i}]}_{rs}+\overline{[\bd_{j}]}_{rs} - [\bd_{i}]_{rs}}{k^2_j - k^2_i} \\
%    \frac{[\bd_{j}]_{rs}- [\bd_{i}]_{rs}
 %   +\overline{[\bd_{j}]}_{rs}-\overline{[\bd_{i}]}_{rs} }{k^2_j - k^2_i} 
 & =  \frac{1}{k_j+k_i}\frac{[\bd_{j}]_{rs}- [\bd_{i}]_{rs}
      +\overline{[\bd_{j}]}_{rs}-\overline{[\bd_{i}]}_{rs} }{k_j - k_i}.
\end{align}
Taking the limit $k_j\to k_i$, we get
\begin{align}
2 \bm_{ii}^{(1)} = 
\frac{1}{2k_i}  \Big( \partial_k \bd_{i} + \overline{\partial_k \bd_{i}} \Big) = 
\frac{1}{k_i}\Re \big( \partial_k \bd_i \big), \quad i = 1,\ldots,n.
  \label{eqn:mii1}
\end{align}
For the contribution of the rank-2 term \eqref{eqn:mij2} we have
\begin{align}   
\left[\bm_{ij}^{(2)} \right]_{rs} + \left[ \bm_{ji}^{(2)} \right]_{rs}  = 
- \imath \frac{[\bb_{ij}]_{rs}}{k_j-k_i}- \imath \frac{[\bb_{ji}]_{rs}}{k_i-k_j}.
\end{align}
Since $[\bb_{ij}]_{rs}=\int\limits_{\partial \Omega} \overline{u^r(\bx;k_i}){u^s(\bx;k_j )} d\Sigma$, we have 
\begin{align*}
- \left[\bm_{ij}^{(2)} \right]_{rs} - \left[ \bm_{ji}^{(2)} \right]_{rs} = 
   \frac{\imath}{k_j-k_i} \int\limits_{\partial \Omega_I} \overline{u^r(\bx;k_i)}{u^s(\bx; k_j )}d\Sigma +
   \frac{\imath}{k_i-k_j} \int\limits_{\partial \Omega_I}\overline{u^r(\bx; k_j)}{u^s(\bx; k_i)}d\Sigma = \\
     =  \frac{\imath}{k_j-k_i} \int\limits_{\partial \Omega_I}
     \Big( \overline{u^r(\bx;k_i)}\{{u^s(\bx;k_j)}-{u^s(\bx;k_i )}\} 
     - {u^s(\bx;k_i)}\{ \overline{u^r(\bx;k_j)-u^r(\bx;k_i)}\} \Big) d\Sigma.
\end{align*}
Taking the limit $k_j\to k_i$, we obtain
\begin{align}
    -\lim_{j\to i} 
    \left( \left[\bm_{ij}^{(2)} \right]_{rs} + \left[ \bm_{ji}^{(2)} \right]_{rs} \right)=
    \imath \int_{\partial \Omega_I}\Big( 
\overline{u^r(\bx;k_i) }{\partial_k u^s(\bx;k_i)}-{u^s(\bx;k_i)} \overline{\partial_k u^r(\bx;k_i)}  \Big)d\Sigma,
\end{align}
thus 
\begin{align}
     2 \left[\bm_{ii}^{(2)} \right]_{rs} =  \imath \int_{\partial \Omega_I}\Big( 
-\overline{u^r(\bx;k_i) }{\partial_ku^s(\bx;k_i)}+{u^s(k_i,x)} \overline{\partial_k u^r(\bx;k_i)}  \Big)d\Sigma,
\end{align}
which gives
\begin{align}
     2 \bm_{ii}^{(2)} = \imath \bc_{i}, \quad i = 1,\ldots,n.
     \label{eqn:mii2}
\end{align}
Combining relations \eqref{eqn:mii1} and \eqref{eqn:mii2}, we obtain
\begin{align}
    \bm_{ii} = \frac{1}{2k_i} \Re \big( \partial_k \bd_i \big) +
    \frac{\imath}{2} \bc_{i}, \quad i=1,...,n.
\end{align}

\end{proof}
\begin{proof}[Proof of Proposition \ref{prop:sij}]
Relation \eqref{eqn:App-romm1} gives for $i\neq j$ 
\begin{align}
[\bs_{ij}]_{rs}-k^2_i  [\bm_{ij}]_{rs}+\imath  k_i [\bb_{ij}]_{rs}= [\bd_j]_{rs}.
\end{align}
We multiply this relation by $k_j^2$ to obtain
\begin{align}
k^2_j [\bs_{ij}]_{rs}-k^2_j k^2_i  [\bm_{ij}]_{rs}+\imath  k^2_j k_i [\bb_{ij}]_{rs}= k^2_j [\bd_j]_{rs}.
\label{eqn:App-romm3}
\end{align}
Similarly,
\begin{align}
k^2_i [\bs_{ij}]_{rs}-k^2_i k^2_j  [\bm_{ij}]_{rs}-\imath k^2_i k_j [\bb_{ij}]_{rs}= k^2_i \overline{[\bd_i]}_{sr}.
\label{eqn:App-romm4}
\end{align}
Subtracting \eqref{eqn:App-romm4} from \eqref{eqn:App-romm3} and dividing we get
\begin{align}
[\bs_{ij}]_{rs} & = \frac{k^2_j [\bd_j]_{rs}- k^2_i \overline{[\bd_i]}_{sr}}{k^2_j-k^2_i} 
- \frac{\imath  k^2_j k_i [\bb_{ij}]_{rs}+\imath k^2_i k_j [\bb_{ij}]_{rs}}{k^2_j-k^2_i} \\
& = \frac{ k^2_i \overline{[\bd_i]}_{sr}-k^2_j [\bd_j]_{rs}}{k^2_i-k^2_j} 
- \imath\frac{  k^2_j k_i + k^2_i k_j }{k^2_j-k^2_i}[\bb_{ij}]_{rs}, \quad r,s = 1,\ldots,m, \ i \neq j.
\end{align}
Using again the complex symmetry of the data matrix as in \eqref{eqn:bdis} we obtain the result.
\end{proof}
\begin{proof}[Proof of Proposition \ref{prop:sjj}]
We denote $\bff_j := k^2_j \mathbf d_j$, $j = 1,\ldots,n$. Therefore the entries of the stiffness matrix blocks 
can be expressed as
\begin{align}
    [\bs_{ij}]_{rs}= \frac{ \overline{[\mathbf \bff_i]}_{rs}- [\mathbf \bff_j]_{rs}}{k^2_i-k^2_j}-\imath\frac{k^2_j k_i + k^2_i k_j}{k_i+k_j}\frac{  [\bb_{ij}]_{rs}}{k_i-k_j}, \quad r,s=1,\ldots,m,
\end{align}
for $i \neq j$. 
Similarly to the proof of Proposition~\ref{prop:mjj}, we  obtain
\begin{equation}
\begin{split}
2 [\bs_{ii}]_{rs} = & 
\frac{1}{k_i}\Big([\partial_k \mathbf  \bff_i]_{rs}+ \overline{[\partial_k \mathbf  \bff_i]}_{rs} \Big) + \\
& \frac{\imath 2k_i^{3}}{2k_i}\int_{\partial \Omega_I}\Big( 
-\overline{u^r(\bx;k_i) } {\partial_k u^s(\bx;k_i)}+{u^s(\bx;k_i)} \overline{\partial_k u^r(\bx;k_i)}  \Big)d\Sigma,
\end{split}
\end{equation}
therefore
\begin{equation}
\begin{split}
   2 [\bs_{ii}]_{rs} = &\frac{1}{2k_i} \Big( k_i^2 [\partial_k \bd_{i}]_{rs} +k^2_i[ \bd_{i}]_{rs}+ 
    k_i^2 \overline{[\partial_k \bd_{i}]}_{sr} + k^2_i \overline{[ \bd_{i}]}_{sr} \Big)+\\
    & \imath k_i^{2}\int_{\partial \Omega_I}\Big( - \overline{u^r(\bx;k_i) } {\partial_k u^s(\bx;k_i)} + 
    {u^s(\bx;k_i)} \overline{\partial_k u^r(\bx;k_i)}  \Big) d\Sigma,
\end{split}
\end{equation}
for $i = 1,\ldots,n$.
Finally, using the definition \eqref{eqn:cblocks} we find that
\begin{align} 
    \bs_{ii} = \frac{1}{2} \Big( k_i \Re ( \partial_k \bd_i )+ 2 \Re(\bd_i) \Big) 
+ \frac{\imath k_i^2}{2} \bc_i, \quad i=1,\ldots,n.
\end{align}
\end{proof}

\section{Proof of Theorem~\ref{thm:uderiv}}
\label{app:diff}
The proof of Theorem~\ref{thm:uderiv}
relies on the following variant of the implicit function theorem, 
see, e.g., \cite{Connolly1990}.
\begin{theorem}
Let $F: \R \times H \to W$ be a function between the Banach spaces $H$ and $W$. 
Assume that there exists an open set $I \subset \R$ such that for every 
$k \in I$ there exists a unique $u = u(k)\in H$ satisfying  
\begin{align}
F(k, u)=0. 
\label{B1 Appendinx}
\end{align}
Then if the functions
\begin{align}
F, \partial_u F : \R \times H\to W
\end{align} 
are continuous, and
\begin{align}
\fa k \in I: \; (\partial_u F(k,u))^{-1} : W \to H
\end{align} 
exists and is bounded, then there exists a continuous map such that
\begin{align}
I \ni k\mapsto u(k) \in H.
\end{align}
Finally, provided that $\partial_k F$ is continuous, we obtain that $u$ is Frech\'{e}t-differentiable 
and its derivative at $k_0$ is given by
\begin{align}
[\partial_k u](k_0) = - \left\{ \partial_u F(k_0,u(k_0)) \right\}^{-1} \partial_k F(k_0,u(k_0)).
\label{eqn:dkuk0}
\end{align}
\end{theorem}

For the proof of Theorem~\ref{thm:uderiv} we take 
\begin{align}
F^{(s)}: \; (k,u) \in \R_+ \times H^1(\Omega) \to {H^1(\Omega)'}, \quad s = 1,\ldots,m,
\end{align}
defined by \eqref{eqn:opf}. For every open interval $I\subset \R_+$, 
relation \eqref{B1 Appendinx} is valid by the well posedness of the forward bondary value problem.
Therefore we get
\begin{align}
\partial_u F^{(s)} \left( k_0, u^{(s)}(k_0) \right) = 
\mathcal S - k_0^2 \mathcal M + \imath k_0\mathcal B, %\in \mathcal{L}
\label{eqn:dufs}
\end{align}
and
\begin{align}
\partial_k F^{(s)} \left( k_0, u^{(s)}(k_0) \right) = 
(\mathcal - 2 k_0 \mathcal M +\imath \mathcal B) u^{(s)}(k_0). %\in \mathcal{L}
\label{eqn:dkfs}
\end{align}
Combining relations \eqref{eqn:dufs},  \eqref{eqn:dkfs}, and \eqref{eqn:dkuk0}, we obtain
\begin{align}
\left[ \partial_k u^{(s)} \right](k_0) = 
\left( \mathcal S - k_0^2 \mathcal M + \imath k_0 \mathcal B \right)^{-1} 
\left( 2 k_0 \mathcal M u^{(s)} (k_0) + \imath \mathcal B u^{(s)}(k_0) \right).
\end{align}
Therefore, to compute $w^{(s)} = \partial_k u^{(s)}(k_0)$ we need to solve equation
\eqref{eqn:schrodderiv} with boundary condition \eqref{eqn:bcderiv}.

\section{Proof sketch of Theorem \ref{thm:fwdpde}}
\label{app:fwdpde}
In this section we give a sketch of the proof of Theorem \ref{thm:fwdpde}. 
We follow a setting similar to that in \cite{Besov2026}. 
Therefore we take the complex conjugate of equation \eqref{eqn:weaksom}, and we equivalently seek
for a solution $u^{(s)}\in H^1(\Omega)$ such that for all $v \in H^1(\Omega)$ it satisfies
\begin{equation}
\int_\Omega {\nabla u^{(s)}} \cdot \overline {\nabla {v}} \; d \bx  - 
k^2 \int_\Omega \mu {u^{(s)}} \overline{v }d \bx - 
\imath k \int_{\partial \Omega_I} {u^{(s)}} \overline{v} d\Sigma = 
\int_{\partial \Omega_I} {p_s} \overline{v} d\Sigma.
\label{eqn:weaksomconj}
\end{equation}
%\begin{proof}[Proof of Theorem~\ref{thm:fwdpde}]
We define the anti-linear forms 
$a_1,a_2:H^1(\Omega)^2\to \C$ as
\begin{align}
a_1(u,v) & =\int_\Omega \nabla u \cdot \cl {\nabla v} d\bx-\imath k\int_{\partial \Omega_I} u\cl vd\Sigma, \\
a_2(u,v)& =-\int_\Omega \mu u\overline{v}d\bx, 
\end{align}
for $u, v \in H^1(\Omega)$.
We note that $a_1$ is coercive and bounded, while $a_2$ is bounded. 

We denote the linear Riesz isomorphism as
\begin{align}
    \Phi: H^1(\Omega)\to \overline{H^1(\Omega)}', 
\end{align}
with $\Phi u= \langle u,\cdot \rangle_{\overline{H^1(\Omega)}'}$ for $u \in H^1(\Omega)$, where $\overline{H^1(\Omega)}'$ denotes the anti-dual of the Sobolev space $H^1(\Omega)$.
Using the Lax-Milgram lemma, we define the operator $\mathcal T:H^1(\Omega)\to H^1(\Omega)$ 
as
\begin{equation}
a_1(u,v) = \langle \mathcal Tu, v \rangle_{\overline{H^1(\Omega)}'},
\end{equation}
with $\mathcal T$ being one-to-one and onto. 

We also define
\begin{align}
    \mathcal W: L^2(\Omega) \to \overline{H^1(\Omega)}', \text{ with } 
u \stackrel{\mathcal W }{\mapsto} a_2(u,\cdot)
\end{align}
and
\begin{align}
\mathcal A_1 & = \mathcal T^{-1} \Phi^{-1} \mathcal W: L^2(\Omega) \to H^1(\Omega),  \\
\mathcal A & = \mathcal A_1 \circ id_{H^1(\Omega) \to L^2(\Omega)}: 
H^1(\Omega) \stackrel{c}{\subspace} L^2(\Omega)\to H^1(\Omega) , \quad s \mapsto \mathcal A_1 s,
\end{align}
where $id_{H^1(\Omega) \to L^2(\Omega)}$ is the compact embedding of $H^1(\Omega)$ into $L^2(\Omega).$
%Note that $\mathcal A$ is bounded as composition of bounded operators.
Notice now that we can  write $a_1(\mathcal Av,w)=a_2(v,w),$ given $v,w \in H^1(\Omega)$.
We claim that the operator $\mathcal I+k^2 \mathcal A$ is injective.

Finding a solution of the weak boundary value problem \eqref{eqn:weaksomconj} is equivalent to finding an element $u^{(s)}\in H^1(\Omega)$ 
such that for all $v \in H^1(\Omega)$ it satisfies
\begin{align}
a_1(u^{(s)},v)+k^2 a_2(u^{(s)},v) & = \langle  P^{(s)},v\rangle_{\overline{H^1(\Omega)}'} \iff \\
a_1(u^{(s)},v)+k^2 a_1(\mathcal Au^{(s)}, v) & = \langle P^{(s)},v\rangle_{\overline{H^1(\Omega)}'} \iff \\
a_1(u^{(s)} + k^2\mathcal Au^{(s)}, v) & = \langle  P^{(s)},v\rangle_{\overline{H^1(\Omega)}'} \iff \\
\left\langle \mathcal T \left( u^{(s)} + k^2 \mathcal Au^{(s)} \right), v \right\rangle_{\overline{H^1(\Omega)}'} & 
= \langle P^{(s)}, v\rangle_{\overline{H^1(\Omega)}'},
\end{align}
therefore
\begin{align}
\Phi \mathcal T (\mathcal I+k^2\mathcal A)u^{(s)} & \stackrel{\overline{H^1(\Omega)}'}{=}P^{(s)} \iff  \\
(\mathcal I+k^2 \mathcal A) u^{(s)} & = \mathcal T^{-1} \Phi^{-1} P^{(s)} \in H^1(\Omega).
\label{eqn:operus}
\end{align}
The operator $\mathcal A \in \mathcal{L}(H^1(\Omega),H^1(\Omega))$ is compact and $\mathcal I+k^2\mathcal A$ is injective.  Therefore the Fredholm alternative gives that there exists a unique solution $u^{(s)}\in H^1(\Omega) $ that satisfies equation \eqref{eqn:operus}. We also obtain the following bound on the solution
\begin{align*}
    \| u^{(s)} \|_{H^1(\Omega)} \leq & 
    \| (\mathcal I+k^2\mathcal A)^{-1}\|_{\mathcal{L}(H^1(\Omega),H^1(\Omega))}  
    \| \mathcal T^{-1}\|_{\mathcal{L}(H^1(\Omega),H^1(\Omega))} \\
    & \| \Phi^{-1}\|_{\mathcal{L} (H^1(\Omega),\overline{H^1(\Omega)}')} 
    \| P^{(s)} \|_{\overline{H^1(\Omega)}'}.
\end{align*}
%\end{proof}
%\begin{remark}
So far we established that for all $v \in H^1(\Omega)$, there exists a unique weak solution of the weak boundary value problem
\eqref{eqn:weaksomconj}. By taking the complex conjugate of 
\eqref{eqn:weaksomconj}, we obtain that there exists a unique solution of equation \eqref{eqn:weaksom}.
%\end{remark}

\bibliographystyle{siam}
\bibliography{ref}
\section*{Author Contributions}
Both authors contributed equally to this work.

\section*{Funding}
A.V. Mamonov was supported in part by the U.S. National Science
Foundation under award DMS-2309197. This material is based upon research supported in part
by the U.S. Office of Naval Research under award number N00014-26-1-2023 to A.V. Mamonov.

\end{document}